\documentclass[journal]{IEEEtran}

\usepackage{cite}
\usepackage{amsmath,amssymb,amsfonts}
\usepackage{algorithmic}
\usepackage{graphicx}
\usepackage{textcomp}
\usepackage{footmisc}
\usepackage{amsmath,bm}
\usepackage{ wasysym }

\usepackage{enumerate}

\newenvironment{proof}
{\textit{Proof:} }
{\hfill $\blacksquare$}

\newenvironment{proof2}
{\textit{Proof of Proposition \ref{prop:updatelaw}:} }
{\hfill $\blacksquare$}

\usepackage{url}
\usepackage{hyperref}

\usepackage{amsmath} %
\usepackage{amssymb} %
\usepackage{multirow}
\usepackage{dsfont}
\usepackage{bm} %
\usepackage{url}
\usepackage{balance}
\usepackage{color}
\graphicspath{{./Figures/}}
\usepackage{array}

\usepackage{cleveref}
\usepackage{footmisc}

\usepackage{flushend}

\newcommand*\circled[1]{\raisebox{.5pt}{\textcircled{\raisebox{-.9pt} {#1}}}}

\makeatletter
\newif\if@restonecol
\makeatother

\usepackage[linesnumbered,ruled,vlined,onelanguage]{algorithm2e}

\newtheorem{theorem}{Theorem}

\newtheorem{assumption}{Assumption}
\newtheorem{lemma}{Lemma}

\newtheorem{proposition}{Proposition}

\newtheorem{problem}{Problem}

\usepackage{subcaption}
\usepackage{mathtools} 
\usepackage{accents}
\DeclareMathSymbol{\shortminus}{\mathbin}{AMSa}{"39}

\usepackage{cancel}

\allowdisplaybreaks

\title{Distributed Proximal Parameterized Optimization with Applications to Safe Distributed Control}%

\author{Sze Zheng Yong,~\IEEEmembership{Senior Member,~IEEE} and Tarun Pati,~\IEEEmembership{Student Member,~IEEE} %
\thanks{ S. Z. Yong and T. Pati are with the Mechanical and Industrial Engineering Department, Northeastern University, Boston, MA 02115 (email: {\tt \{s.yong,pati.ta\}@northeastern.edu}). This work was supported in part by NSF grant CNS-2313814. (Corresponding
author: S. Z. Yong)} %
}
\usepackage{eso-pic}
\newcommand{\ieeenotice}{\AddToShipoutPictureBG*{\AtPageUpperLeft{\put(\LenToUnit{0.6in},\LenToUnit{-0.3in}){\parbox[t]{\dimexpr\paperwidth-1.2in\relax}{\footnotesize\centering \textcopyright~2026 IEEE. This work has been accepted for publication in the IEEE Transactions on Automatic Control. Personal use of this material is permitted. Permission from IEEE must be obtained for all other uses, in any current or future media, including reprinting/republishing this material for advertising or promotional purposes, creating new collective works, for resale or redistribution to servers or lists, or reuse of any copyrighted component of this work in other works.}}}}}
\begin{document}
\ieeenotice

\maketitle
\thispagestyle{empty} %

\begin{abstract}
This work presents a novel distributed algorithm for solving parameterized constraint-coupled optimization problems in continuous time. Our approach, based on contraction theory, %
guarantees constraint satisfaction with {continuous} solutions, maintains efficient communication, and achieves exponential convergence arbitrarily close to the optimal solution, even when parameters change rapidly. We also apply our algorithm to safe distributed control problems, ensuring both safety and optimal performance while the system states evolve continuously. Furthermore, our method can be seen as a new %
distributed and violation-free approach for a class of time-varying convex optimization problems in networked systems. Simulations of a safe coordination problem in a multi-agent system demonstrate the effectiveness and efficiency of our proposed approach.
\end{abstract}


\section{Introduction}

Distributed optimization is a cornerstone of engineering tasks like parameter estimation, resource allocation, and source localization. In these applications, feedback controllers are often used to manage safety-critical networked and multi-agent systems, with safety constraints integrated into an optimization problem. Thus, the optimization algorithm must be \emph{violation-free}, even during transients. Moreover, it needs to be distributed and scalable, enabling each subsystem or agent to work efficiently with only local information, regardless of the network's size or number of agents.

\emph{Literature Review:} The design of distributed algorithms for constrained optimization has been extensively explored in the literature, with  comprehensive  surveys available in \cite{nedic2018distributed,yang2019survey}. However, only a limited number of  distributed algorithms for constraint-coupled optimization problems satisfy safety constraints  throughout their execution even when they are terminated early or during transients. Algorithms with such a property are called violation-free \cite{tan2024continuous} or anytime \cite{mestres2023distributed}. Many of these methods achieve only approximately optimal solutions, e.g.,  \cite{wu2023distributed,abeynanda2023primal}, whereas recent approaches in  \cite{tan2024continuous,mestres2023distributed} demonstrate asymptotic convergence to the optimal solution, including for a relaxed economic dispatch problem  \cite{cherukuri2015distributed}, although they lack a clear characterization of the convergence rate.

The problem of designing distributed violation-free algorithms for constrained optimization problems is highly relevant for safe distributed control problems with multi-agent control barrier functions (CBFs), e.g., \cite{borrmann2015control,wang2017safety,jankovic2021collision}, where it is imperative that coupled safety constraints are satisfied at all times. However, these multi-agent CBFs are parameterized by the time-varying states of the agents and thus, distributed violation-free algorithms are instead needed for \emph{constrained parameterized optimization problems} that most non-parameterized approaches are ill-suited to solve. An exception is the distributed parameterized approach in \cite{tan2024continuous}, but their algorithm is restricted to a limited class of slowly time-varying parameters/system dynamics and is not easily generalizable to safe multi-agent CBF problems with fast evolving system dynamics, in addition to involving undesirable {discontinuous}/chattering solutions.

Therefore, another relevant body of literature pertains to that of time-varying convex optimization (cf. surveys in \cite{dall2020optimization,simonetto2020time} and references therein). Of particular interest to this work is the contraction-based approach 
using proximal primal-dual gradient dynamics for composite minimization in \cite{davydov2024time} to achieve equilibrium tracking at an exponential rate that we will leverage for distributed consensus {with continuously differentiable signals} among agents with time-varying state dynamics. %
A similar approach has been applied to design control barrier function-based quadratic programs, e.g., \cite{ames2016control,pati2023robust},
as continuous-time system dynamics, termed control barrier proximal dynamics \cite{marvi2024control}, that are often more computationally efficient. However, this approach is neither violation-free nor distributed, which are two key requirements of our approach. %

\emph{Contributions:}
This work proposes a distributed continuous-time  algorithm for parameterized
optimization problems  with coupled linear constraints. Specifically, our contributions are:
\begin{enumerate}[1)]
    \item Building upon contraction properties of proximal primal-dual gradient dynamics in \cite{davydov2024time} {with required technical modifications/extensions}, we develop a distributed update law such that the iterated variables converge \emph{exponentially fast} and arbitrarily closely to their time-varying optimal values {with \emph{continuously differentiable} trajectories}, even when the parameters vary quickly, while ensuring the coupled constraints hold at all times. In contrast, existing violation-free approaches often exhibit undesirable chattering, only have asymptotic convergence, and/or only apply when parameters vary slowly or are constant;

    \item We derive upper and lower bounds on the optimality gap, i.e., the gap between the optimal cost of a centralized approach and the cost obtained with our distributed approach, and show that this gap also exponentially converges arbitrarily close to zero;
\item The proposed algorithm is %
as efficient in 
communication as the best existing distributed optimization results, e.g., \cite{tan2024continuous}, while having stronger convergence guarantees; %
\item We apply the distributed parameterized optimization algorithm to  safe distributed control problems that are control barrier function-based, with no restrictions on the evolution of the state dynamics of the agents and with safety/violation-free guarantees even during transients;
\item  Further, our work extends the literature on time-varying convex optimization, e.g., \cite{davydov2024time},  {by proposing a distributed and violation-free approach} for solving a specific class of these problems. This contribution enhances the scalability of such problems for large-scale (multi-agent) networks.
\end{enumerate}

\section{Notations and Problem Formulation}

\emph{Notations:} $\mathbb{R}$ is the set of real numbers, and  $\mathbb{R}^n$ denotes the $n$-dimensional Euclidean vector space with (weighted) 
vector norms $\|v\|_P=\sqrt{v^\top P v}$ and $\|v\|=\sqrt{v^\top  v}$. For two matrices/vectors $A$ and $B$ of proper dimensions, %
$[A,B]$ denotes their horizontal stacking and  $[A; B]$ their vertical stacking, while $\textnormal{blkdiag}(A,B)$ denotes a block diagonal matrix with diagonal blocks $A$ and $B$. Vector inequalities are to be interpreted element-wise, whereas $0$ and $\mathds{1}$ refer to matrices/vectors of appropriate dimensions with all entries being 0 and 1, respectively, and $I_n$ is an identity matrix of size $n\times n$. Further, given a vector $v \in \mathbb{R}^n$, $\textnormal{ReLU}(v)=\max\{v,0\}$ with element-wise maxima, and for a square $M\in \mathbb{R}^{n\times n}$, $\underline{\lambda}(M),\overline{\lambda}(M)$ denote its smallest and largest eigenvalues.

\subsection{Problem Formulation}
We consider a centralized parameterized optimization problem with a separable cost function $J(\mathbf{x},\mathbf{p})={f(\mathbf{x};\mathbf{p})}=\sum_{i\in\mathcal{I}} f_i(\mathbf{x}_i;p_i)$ and coupled linear constraints (a special case of a time-varying convex optimization problem in \cite{davydov2024time}):
 \begin{align}\label{eq:problem}
 \begin{array}{c}
	\underset{\mathbf{x}_1, \hdots, \mathbf{x}_N}{\min} \;  \sum_{i\in\mathcal{I}} f_i(\mathbf{x}_i;p_i)\\
    \text{s.t.} \quad \sum_{i\in\mathcal{I}} (\mathbf{a}_i^{m} (p_i))^\top\mathbf{x}_i+b_i^m(p_i) \le 0, \quad \forall m \in \mathcal{M},
    \end{array}
\end{align} 
with agent set $\mathcal{I}=\{1,\hdots,N\}$ and constraint set $\mathcal{M}=\{1,\hdots,M\}$, where $p_i \in \mathbb{R}^{n_i}$, $i\in\mathcal{I}$ is a time-varying parameter vector, $N$ is the number of agents and $M$ is the number of coupled linear  constraints. For brevity, denote $\mathbf{x}=[\mathbf{x}_1;\hdots;\mathbf{x}_N]$ and %
{$\mathbf{p}=[p_1;\hdots;p_N]$}, as well as $\mathbf{a}^m(\mathbf{p})=[\mathbf{a}_1^m(p_1);\hdots;\mathbf{a}_N^m(p_N)]$, $\mathbf{b}^m(\mathbf{p})=[b_1^m(p_1);\hdots;b_N^m(p_N)]$, $\forall m \in \mathcal{M}$, and  $\mathbf{a}_i(p_i)=[\mathbf{a}_i^1(p_i);\hdots;\mathbf{a}_i^M(p_i)]$, $\mathbf{b}_i(p_i)=[b_i^1(p_i);\hdots;b_i^M(p_i)]$, $\forall i \in \mathcal{I}$.

\begin{assumption}\label{assp1}
The functions $f_i$, $\forall i\in \mathcal{I}$ are  continuously differentiable, strongly convex, %
and strongly smooth in $\mathbf{x}_i$. 
\end{assumption}
\begin{assumption}\label{assp2}
The optimal value of \eqref{eq:problem} is finite.
\end{assumption}
\begin{assumption}\label{assp3}
Only $\mathbf{a}_i(p_i)$, $\mathbf{b}_i(p_i)$ and $f_i(\cdot;p_i)$ are known to agent $i$.
\end{assumption}

\begin{assumption}\label{assp4}
The $N$ agents communicate over a connected and undirected graph $\mathcal{G}=(\mathcal{I},E)$, where $(i,j)\in E$ represents the agents $i,j$ %
with communication with each other.
\end{assumption}

The associated Laplacian matrix of the communication graph $\mathcal{G}$ is denoted as $L$ and $\boldsymbol{\mathit{l}}_i$ is its $i$-th row.

Then, the objective of this work can be stated as follows:
\begin{problem}\label{prob:1}
    Design a continuous-time distributed algorithm that solves the centralized parameterized  optimization problem for multi-agent systems in \eqref{eq:problem}  while satisfying all coupled constraints at all times (i.e., with a violation-free property), which has good asymptotic equilibrium tracking properties (i.e., convergence to an arbitrarily close approximation of the optimal solution and signal %
    {continuity}), even as the parameters $\mathbf{p}(t)$ vary in time with any variation rate $\dot{\mathbf{p}}(t)$. 
\end{problem}

\section{Proposed Approach}

{In this section, we propose a distributed %
algorithm to address Problem \ref{prob:1}. Specifically, we first review in Section \ref{sec:equivLocalProblems} some relevant equivalent and local parameterized problems and their properties from the literature, which also apply to our design framework. Then, we introduce corresponding modified problems that enable us to derive a distributed proximal update law {with continuously differentiable solutions} in Section \ref{sec:update}. Finally, we present the proposed distributed algorithm and its violation-free and optimality properties in Section \ref{sec:algorithm}.}

\subsection{Equivalent and Local Parameterized Problems}\label{sec:equivLocalProblems}
\noindent\emph{Equivalent Parameterized Problem:} Let $\{y_i^m\}_{i \in \mathcal{I},m\in\mathcal{M}}$ with $y_i^m \in \mathbb{R}$ be auxiliary decision variables and denote $\mathbf{y}^m=[y_1^m;\hdots;y_N^m] \in \mathbb{R}^N$, $\forall m \in \mathcal{M}$, $\mathbf{y}_i=[y_i^1;\hdots;y_i^M] \in \mathbb{R}^M$, $\forall i\in\mathcal{I}$,  and $\mathbf{y}=[\mathbf{y}^1;\hdots;\mathbf{y}^M]\in \mathbb{R}^{MN}$.

By \cite[Proposition 1]{tan2024continuous} and \cite[Proposition 4.1]{mestres2023distributed}, the optimization problem in \eqref{eq:problem} is \emph{equivalent} to the following optimization problem (with constraints ordered by the agents):
\begin{align}\label{eq:eqproblem}
 \begin{array}{c}
	\underset{\mathbf{x},\mathbf{y}}{\min} \;  \sum_{i\in\mathcal{I}} f_i(\mathbf{x}_i;p_i)\\
    \text{s.t.} \ \  (A_i(p_i))^\top\mathbf{x}_i+(I_M \otimes \boldsymbol{\mathit{l}}_i)\mathbf{y}+\mathbf{b}_i(p_i) \le 0, \  \forall i \in \mathcal{I},
    \end{array}\hspace{-0.2cm}
\end{align} 
where $A_i(p_i)=[\mathbf{a}_i^1(p_i),\hdots,\mathbf{a}_i^M(p_i)] \in \mathbb{R}^{d_i\times M}$ and $\otimes$ is the Kronecker product. One can verify that $(I_M \otimes \boldsymbol{\mathit{l}}_i)\mathbf{y}=\sum_{j\in \mathcal{N}_i} (\mathbf{y}_i-\mathbf{y}_j),$
where $\mathcal{N}_i$ is the set of neighbors of agent $i$, i.e., $\mathcal{N}_i=\{j \mid (i,j) \in E\}$ of the communication graph $\mathcal{G}$.

\emph{Local Parameterized Problem:} Then, \cite{tan2024continuous} further proposed the following  local (parameterized) optimization problems for agent $i\in \mathcal{I}$, where $y$'s are viewed as independent variables instead of decision variables that will be separately designed:
\begin{align}\label{eq:localproblem}
 \begin{array}{c}
	 \phi_i(\mathbf{y})=\underset{\mathbf{x}_i}{\min} \;   f_i(\mathbf{x}_i;p_i)\\
    \text{s.t.} \ \  (A_i(p_i))^\top\mathbf{x}_i+\sum_{j\in \mathcal{N}_i} (\mathbf{y}_i-\mathbf{y}_j)+\mathbf{b}_i(p_i) \le 0, 
    \end{array}\hspace{-0.5cm}
\end{align}
which satisfies a \emph{violation-free} property, as described in the following proposition from \cite[Proposition 2]{tan2024continuous}.  This \emph{violation-free} property, also known as the \emph{anytime} or \emph{forward invariance} property \cite{mestres2023distributed}, ensures that feasible solutions to the local (parameterized) optimization problem in \eqref{eq:localproblem} are also feasible for the centralized (parameterized) optimization problem in \eqref{eq:problem}.

\begin{proposition}[Violation-Free Property]\label{prop1} \cite[Proposition 2]{tan2024continuous} For any given $\mathbf{y}\in \mathbb{R}^{MN}$, if $\mathbf{x}_i$, $i \in \mathcal{I}$, is feasible to the local optimization problem in \eqref{eq:localproblem}, then the stacked vector $[\mathbf{x}_1 ; \hdots; \mathbf{x}_N ]$ is a feasible solution to \eqref{eq:problem}.
\end{proposition}

Additionally, we assume the following about the local problems in \eqref{eq:localproblem}, which suffices to ensure that for any $\mathbf{y} \in \mathbb{R}^{NM}$, Slater's conditions hold for all local optimization problems, i.e., there exists a strictly feasible $\mathbf{x}_i$ for \eqref{eq:localproblem} for each $i\in \mathcal{I}$.

\begin{assumption}\label{assp5}
For all $p_i$, $i\in \mathcal{I}$, $A_i(p_i) \in \mathbb{R}^{d_i \times M}$ satisfies $a_{\min,i}I_{M} \preceq (A_i(p_i))^\top A_i(p_i) \preceq a_{\max,i}I_{M}$ for $a_{\min,i}, a_{\max,i} \in \mathbb{R}_{>0}$. Moreover, for all $\mathbf{p}$, {the matrix $\tilde{A}(\mathbf{p})$ with $i$-th block row $[\,0,\hdots,(A_i(p_i))^\top,\hdots,0,\ I_M \otimes \boldsymbol{\mathit{l}}_i]$} satisfies $\tilde{a}_{\min}I_{MN} \preceq \tilde{A}(\mathbf{p}) (\tilde{A}(\mathbf{p}))^\top \preceq \tilde{a}_{\max}I_{MN}$ for $\tilde{a}_{\min}, \tilde{a}_{\max} \in \mathbb{R}_{>0}$.
\end{assumption}

This assumption enables the contraction of the proposed update law in the following section based on \cite{davydov2024time} {and is implied by the relatively common sufficient condition, e.g., in  \cite{tan2024continuous}, that the matrices have full rank}. In the context of safe distributed control in Section \ref{sec:safe-dCBF}, this assumption ensures that the system's relative degree remains constant (typically true by design) and that the agents sufficiently contribute to  satisfying the distributed control barrier functions. {The exact characterization of when and how this assumption can be satisfied in general multi-agent systems with limited connectivity will be further investigated in a future work. {Further, note that this assumption is not needed for the violation-free property in Proposition \ref{prop1} to hold; hence, even if this assumption is violated, the constraints in \eqref{eq:problem} remain satisfied, albeit suboptimally.}}

\subsection{Distributed Proximal Update Law}\label{sec:update}

Next, we propose an update law for $\mathbf{y}$ such that the optimal values of the local problems converge {arbitrarily close} to the optimal value of the centralized problem. For this purpose, {to leverage the contracting properties of proximal primal-dual gradient flow in \cite{davydov2024time}, we consider a slightly modified version of the equivalent centralized parameterized problem in \eqref{eq:eqproblem}: 
\begin{align}\label{eq:modproblem}
 \begin{array}{c}
	\underset{\mathbf{x},\mathbf{y}}{\min} \;  \sum_{i\in\mathcal{I}} f_i(\mathbf{x}_i;p_i)+\frac{\epsilon}{2}\|\mathbf{y}{\,-\,\mathbf{\bar{y}}}\|^2\\
    \text{s.t.} \ \  (A_i(p_i))^\top\mathbf{x}_i+(I_M \otimes \boldsymbol{\mathit{l}}_i)\mathbf{y}+\mathbf{b}_i(p_i) \le 0, \ \ \forall i \in \mathcal{I},
    \end{array}%
\end{align} 
such that $f(\mathbf{x};\mathbf{p})+\frac{\epsilon}{2} \|\mathbf{y}{\,-\,\mathbf{\bar{y}}}\|^2$ is strongly convex (as required for composite minimization in \cite{davydov2024time}) with an arbitrarily small $\epsilon>0$ {and any constant $\mathbf{\bar{y}} \triangleq [\bar{y}_1^1;\hdots;\bar{y}_N^1;\hdots;\bar{y}_1^M;\hdots;\bar{y}_N^M]\in \mathbb{R}^{MN}$ that can be leveraged as tuning parameters (cf. discussion below Theorem \ref{theorem})}.} 
{This modification allows us to directly} leverage the contracting dynamics of its proximal primal-dual gradient flow for composite minimization in \cite{davydov2024time} for designing the distributed proximal update law {with continuously differentiable solutions}, {as follows with a sufficiently small parameter $\tau>0$ for each agent $i\in \mathcal{I}$:
    \begin{subequations}  \label{eq:updatelaw1}      
    \begin{align}
    \tau \dot{\boldsymbol{\xi}}_i&= - \nabla_{\boldsymbol\xi_i} f_i(\boldsymbol{\xi}_i;p_i) - {\gamma}^{-1} A_i(p_i)  \boldsymbol\mu_i,\\
    \tau \dot{\boldsymbol{\lambda}}_i&=-\gamma\boldsymbol\lambda_i +\boldsymbol\mu_i,\\
    \tau \dot{\hat{y}}_i^m &={-\,}\epsilon (\hat{y}_i^m-\bar{y}_i^m)-\gamma^{-1} \textstyle\sum_{j\in \mathcal{N}_i}(\mu_i^m-\mu_j^m), \quad \forall m \in \mathcal{M},
    \end{align}
    \end{subequations}
    with $\gamma>0$ being the Moreau envelope parameter (that can be used to tune the {regularization} of the solutions), $\epsilon >0$ being an arbitrarily small positive constant, and
    \begin{align}\label{eq:mu}
    \hspace{-0.3cm}\begin{array}{l}
    \boldsymbol\mu_i =[\mu_i^1;\hdots;\mu_i^M]\\
    =\textnormal{ReLU}(A_i(p_i)^\top \boldsymbol{\xi}_i+(I_M\otimes \boldsymbol{\mathit{l}}_i)\hat{\mathbf{y}}+\mathbf{b}_i(p_i)+\gamma \boldsymbol\lambda_i)\\
    =\textnormal{ReLU}(A_i(p_i)^\top \boldsymbol{\xi}_i+\sum_{j\in \mathcal{N}_i}(\hat{\mathbf{y}}_i-\hat{\mathbf{y}}_j)+\mathbf{b}_i(p_i)+\gamma \boldsymbol\lambda_i),
    \end{array}%
    \end{align}
    where $\boldsymbol\xi_i$ are virtual variables playing the role of $\mathbf{x}_i$ but are distinct %
    from $\mathbf{x}_i$ in the local optimization problem in \eqref{eq:localproblem}.}

\begin{proposition}[{Distributed Proximal} Update Law with Contracting Dynamics]\label{prop:updatelaw}
    Suppose Assumptions \ref{assp1}--\ref{assp5} hold and for all $i \in \mathcal{I}$, $\nabla_{\mathbf{x}_i} f_i(\mathbf{x}_i;p_i)$, $\mathbf{a}_i(p_i)$, and $\mathbf{b}_i(p_i)$ are Lipschitz continuous with respect to $p_i$, and  $p_i$ is continuously differentiable with respect to time $t$ {with bounded $\dot{p_i}$}. Let ${\hat{\mathbf{y}}\triangleq [\hat{y}_1^1;\hdots;\hat{y}_N^1;\hdots;\hat{y}_1^M;\hdots;\hat{y}_N^M]\in \mathbb{R}^{MN}}$ be updated according to the %
    distributed proximal update law {in \eqref{eq:updatelaw1}}. 
    Then,  the %
    solution of the stacked dynamics of ${\hat{\mathbf{q}}_i}=[\boldsymbol\xi_i;\boldsymbol\lambda_i; {\hat{\mathbf{y}}_i}]$ in \eqref{eq:updatelaw1} with $\hat{\mathbf{y}}_i=[\hat{y}_i^1;\hdots;\hat{y}_i^M] \in \mathbb{R}^M, i \in \mathcal{I}$ and  ${\hat{\mathbf{q}}}=[{\hat{\mathbf{q}}_1};\hdots;{\hat{\mathbf{q}}_N}]$ 
    is {continuously differentiable} and, with respect to its \emph{time-varying equilibrium curve} $\hat{\mathbf{q}}^*(\mathbf{p}(t))$, %
    satisfies the following  for almost all $t\ge0$:
\begin{subequations}\label{eq:6}
    \begin{gather}
    \begin{array}{r}
        \|{\hat{\mathbf{q}}}(t)\!-\!{\hat{\mathbf{q}}^*}(\mathbf{p}(t))\|_{P(t)} \le %
                {e^{-ct}}\|{\hat{\mathbf{q}}}(0)-{\hat{\mathbf{q}}^*}(\mathbf{p}(0))\|_{P(0)}\\   +\frac{{\ell_{p}}}{c}\int_0^t e^{{-c(t-r)}}{\sqrt{\overline{\lambda}(P(r))}}\|\dot{\mathbf{p}}(r)\| dr,\!\!
        \end{array}\label{eq:bound}\hspace{-0.3cm}\\
        \limsup_{t \to \infty} \|{\hat{\mathbf{q}}}(t)\!-\!{\hat{\mathbf{q}}^*}(\mathbf{p}(t))\|_{P(t)} \!\le\! \frac{{\ell_{p}}}{c^2} \!   \limsup_{t \to \infty} {\sqrt{\overline{\lambda}(P(t))}}\|\dot{\mathbf{p}}(t)\|,\!\!\!\!\!
    \end{gather}
    \end{subequations}
    for some contraction rate\footnote{\label{note1}The contraction rate can be computed using $\tilde{c}$ from \cite[Eq. (27)]{davydov2024time} and the expression at the end of the proof for Lemma \ref{lem:contraction}.} $c >0$ and Lipschitz constant $\ell_{p}$ of the dynamics in \eqref{eq:updatelaw1} with respect to ${\hat{\mathbf{q}}}$ and $p$, respectively, with {a positive definite    $P(t)=\begin{bmatrix}I & \alpha {\tilde{A}(\mathbf{p}(t))^\top}\\\alpha {\tilde{A}(\mathbf{p}(t))} & I\end{bmatrix}$} for all $t\ge 0$, for some $\alpha>0$  (cf. \cite[Eq. (28)]{davydov2024time}), {up to a permutation of $\hat{\mathbf{q}}$}, {where $\hat{\mathbf{q}}^*(\mathbf{p}(t))=[\hat{\mathbf{q}}_1^*;\hdots;\hat{\mathbf{q}}_N^*]$ is the corresponding optimal solution of \eqref{eq:modproblem} %
    with $\hat{\mathbf{q}}_i^*=[\hat{\mathbf{x}}_i^*;\boldsymbol\lambda_i^*; \hat{\mathbf{y}}_i^*]$ and $\boldsymbol\lambda_i^*$ are its optimal KKT multipliers (dual variables)}. %
\end{proposition}

{
Before proving the above proposition, we first provide a slight extension of Theorem  11 in \cite{davydov2024time} for the contraction of time-varying composite minimization problems under similar assumptions, to the case where $A(\mathbf{p}(t))$ is time-varying.

\begin{lemma}\label{lem:contraction}
    Suppose all assumptions in Proposition \ref{prop:updatelaw} hold. Then, the proximal  primal-dual dynamics in \eqref{eq:updatelaw1}  are strongly infinitesimally
contracting with respect to $\|\cdot\|_{P(t)}$ %
for some contraction rate\footref{note1} $c >0$.
\end{lemma}
\begin{proof}
The proof is essentially the same as the one for  \cite[Theorem  11]{davydov2024time}, but instead of the contractivity linear matrix inequality (LMI) in \cite[Eq. (50)]{davydov2024time}, we require a ``stronger" contractivity condition for a non-constant $A(\mathbf{p}(t))$ according to \cite[Definition 2]{lohmiller1998contraction}:
\begin{gather}\label{eq:LMI_mod}
\tau^{-1}P(t)J(\hat{\mathbf{q}})+\tau^{-1}J(\hat{\mathbf{q}})^\top P(t)+\dot{P}(t) \preceq -2 c P(t),
\end{gather}
where $\hat{\mathbf{q}}$ and $P(t)$ are defined above and below \eqref{eq:6},  $J(\hat{\mathbf{q}})$ is the Jacobian of the right hand side of the proximal primal-dual dynamics in \eqref{eq:updatelaw1}, and $\tau$ is added as a (learning rate) parameter.

Since $\dot{p}_i$ is bounded by assumption, there exists a bound $\overline{p}$ on $\dot{P}(t)$ such that $\|{\dot{P}(t)}\|\le \overline{p}$, then %
\begin{align*}%
&\tau^{-1} P(t)J(\hat{\mathbf{q}})+\tau^{-1} J(\hat{\mathbf{q}})^\top P(t)+\dot{P}(t) \\ &\preceq \tau^{-1} P(t)J(\hat{\mathbf{q}})+\tau^{-1} J(\hat{\mathbf{q}})^\top P(t) +\overline{p} I\\
&\preceq -2 \tau^{-1} \tilde{c} P(t) + \overline{p}I \preceq (-2 \tau^{-1}\tilde{c} +\kappa \overline{p}) P(t),
\end{align*}
where the second generalized inequality is a consequence of \cite[Lemma 21]{davydov2024time} with some contraction rate $\tilde{c}$ from \cite[Eq. (27)]{davydov2024time} (that is implicitly dependent on  $\epsilon$), while $\kappa \ge 1$ is some constant for bounding $I \preceq \kappa P(t)$ for all $t$. Then, for a sufficiently small $\tau$, \eqref{eq:LMI_mod} holds with $-2c = -2 \tau^{-1}\tilde{c} +\kappa \overline{p}<0$, and the resulting contraction rate is $c=\tau^{-1}\tilde{c} -\frac{1}{2}\kappa \overline{p}>0$.
\end{proof}

Using the above lemma, we can now prove Proposition \ref{prop:updatelaw}. }

\begin{proof2}%
    We begin by writing the composite minimization problem that is equivalent to {\eqref{eq:modproblem}:}
    \begin{align}\label{eq:compositeproblem}
 \begin{array}{c}
\displaystyle\underset{\mathbf{x},\mathbf{y}}{\min} \;  f(\mathbf{x};\mathbf{p}){\,+\,\frac{\epsilon}{2} \|\mathbf{y}{\,-\,\mathbf{\bar{y}}}\|^2}+ \iota_{\mathcal{C}(\mathbf{p})}((A(\mathbf{p}))^\top\mathbf{x}+\tilde{L}\mathbf{y}),
    \end{array}%
\end{align} 
where %
$A(\mathbf{p})=\textnormal{blkdiag}(A_1(p_1),\hdots,A_N(p_N))$, $\tilde{L} = [(I_M \otimes \boldsymbol{\mathit{l}}_1);\hdots;(I_M \otimes \boldsymbol{\mathit{l}}_N)]$, $\mathbf{b}(p)=[\mathbf{b}_1(p_1);\hdots;\mathbf{b}_N(p_N)]$ and $\iota_{\mathcal{C}(\mathbf{p})}(\mathbf{z})=\begin{cases}0 , & \text{if } \mathbf{z} \in \mathcal{C}(\mathbf{p})= \{\mathbf{z} \le -\mathbf{b}(\mathbf{p})\},\\ \infty, & \text{o.w.}\end{cases}$. 

Then, by leveraging its Moreau envelope {$M_{\gamma \iota_{\mathcal{C}(\mathbf{p})}}(\mathbf{z})$}, which is a {continuously differentiable} function, the \emph{proximal augmented Lagrangian} with parameter $\gamma>0$ \cite{dhingra2018proximal} (with continuously differentiable property) associated with \eqref{eq:compositeproblem} can be defined as
\begin{align*}
\begin{array}{rl}
   \mathcal{L}_\gamma (\mathbf{x},\mathbf{y},\boldsymbol\lambda) &\hspace{-0.2cm}= %
   f(\mathbf{x};\mathbf{p}){\,+\,\frac{\epsilon}{2} \|\mathbf{y}{\,-\,\mathbf{\bar{y}}}\|^2}+ M_{\gamma \iota_{\mathcal{C}(\mathbf{p})}}((A(\mathbf{p}))^\top\mathbf{x}\\
   & \quad +\tilde{L}\mathbf{y}+\gamma \boldsymbol\lambda)-\frac{\gamma}{2}\|\boldsymbol\lambda\|^2,
   \end{array}
\end{align*}
whose saddle points are the solution to the optimization problem in \eqref{eq:compositeproblem}. The parameter-varying \emph{proximal primal-dual gradient dynamics} (PDGD) associated with the above then provides the saddle point dynamics as follows \cite{davydov2024time}:
\begin{subequations}   \label{eq:saddle}     
    \begin{align}
    \dot{\mathbf{x}}&= - \nabla_{\mathbf{x}} f(\mathbf{x};\mathbf{p}) - A(\mathbf{p}) \nabla_{\mathbf{x}} M_{\gamma \iota_{\mathcal{C}(\mathbf{p})}}((A(\mathbf{p}))^\top\mathbf{x}+\tilde{L}\mathbf{y}+\gamma \boldsymbol\lambda)\nonumber\\
    &= - \nabla_{\mathbf{x}} f(\mathbf{x};\mathbf{p}) - {\gamma}^{-1} A(\mathbf{p}) \boldsymbol\mu,\\
    \dot{\boldsymbol{\lambda}}
    &=-\gamma\boldsymbol\lambda +\nabla_{\boldsymbol\lambda} M_{\gamma \iota_{\mathcal{C}(\mathbf{p})}}((A(\mathbf{p}))^\top\mathbf{x}+\tilde{L}\mathbf{y}+\gamma \boldsymbol\lambda)\nonumber\\
    &=-\gamma\boldsymbol\lambda +\boldsymbol\mu,\\
    \dot{\mathbf{y}}&
    =  {-\,}{\epsilon\,(\mathbf{y}}{\,-\,\mathbf{\bar{y}})}- \tilde{L}^\top \nabla_{\mathbf{y}} M_{\gamma \iota_{\mathcal{C}(\mathbf{p})}}((A(\mathbf{p}))^\top\mathbf{x}+\tilde{L}\mathbf{y}+\gamma \boldsymbol\lambda)\nonumber\\
    &={-\,}{\epsilon\,(\mathbf{y}}{\,-\,\mathbf{\bar{y}})}-{\gamma}^{-1} \tilde{L}^\top\boldsymbol\mu,
    \end{align}
    \end{subequations}
    with $\boldsymbol\mu=[\boldsymbol\mu_1;\hdots;\boldsymbol\mu_N]=\text{ReLU}((A(\mathbf{p}))^\top\mathbf{x}+\tilde{L}\mathbf{y}+\mathbf{b}(\mathbf{p})+\gamma \boldsymbol\lambda)$ and $\boldsymbol\mu_i \in \mathbb{R}^M$, $i \in \mathcal{I}$, where $\textnormal{ReLU}(v)=\max\{v,0\}$ and the gradient of the Moreau envelope is $\nabla_v M_{\gamma \iota_{\{Pv \le w\}}}(Pv)=\gamma^{-1} P^\top \textnormal{ReLU}(Pv-w)$, as shown in \cite[Eq. (28)]{marvi2024control}. 

    Next, let $\boldsymbol\mu=[\mu_1^1; \hdots; \mu_1^M; \hdots ; \mu_N^1;\hdots;\mu_N^M]$ and define the corresponding $\tilde{\boldsymbol\mu}=[\mu_1^1;\hdots;\mu_N^1;\hdots;\mu_1^M;\hdots;\mu_N^M]$. %
    Then, 
    \begin{align*}
    \begin{array}{ll}
        \tilde{L}^\top \boldsymbol\mu&= \sum_{i\in\mathcal{I}} (I_M\otimes \boldsymbol{\mathit{l}}_i)^\top \boldsymbol\mu_i =(I_M \otimes L) \tilde{\boldsymbol\mu}\\
        &=\begin{bmatrix}[\textstyle\sum_{j\in \mathcal{N}_1} \boldsymbol\mu_1^1 -\boldsymbol\mu_j^1; \hdots; \sum_{j\in \mathcal{N}_N} \boldsymbol\mu_N^1 -\boldsymbol\mu_j^1]\\ \vdots \\  [\sum_{j\in \mathcal{N}_1} \boldsymbol\mu_1^M -\boldsymbol\mu_j^M; \hdots; \sum_{j\in \mathcal{N}_N} \boldsymbol\mu_N^M -\boldsymbol\mu_j^M] \end{bmatrix},\hspace*{-0.3cm}
        \end{array}
    \end{align*}
    where the second equality follows from the fact that $L=L^\top$, as proven in the proof of \cite[Proposition 3]{tan2024continuous}. Then, using the above,  it can be observed that the above equations in \eqref{eq:saddle} can be distributed as in \eqref{eq:updatelaw1}, where we added a (learning rate) parameter $\tau>0$ for tuning the speed of convergence, {used $\boldsymbol\xi_i$ in place of $\mathbf{x}_i$ to distinguish it from $\mathbf{x}_i$ in the local optimization problem in \eqref{eq:localproblem}, and utilized $\hat{\mathbf{y}}$ instead of $\mathbf{y}$ to emphasize that it is an ``estimate" obtained from the update law of the optimal $\mathbf{y}$ that solves \eqref{eq:modproblem}}.

    The rest of the proof, including the strong infinitesimal contractivity of the PDGD in \eqref{eq:saddle}, {follows from Lemma \ref{lem:contraction} (as well as Theorems 2 and 11 in \cite{davydov2024time} on which the lemma is based) under similar assumptions.} %
\end{proof2}

The above results indicate that the equilibrium tracking error $\|{\hat{\mathbf{q}}}(t)-{\hat{\mathbf{q}}^*}(\mathbf{p}(t))\|_{P(t)}$, including for $\|{\hat{\mathbf{y}}}(t)-{\hat{\mathbf{y}}^*}(\mathbf{p}(t))\|$ since ${\hat{\mathbf{y}}}(t)$ is a subvector of ${\hat{\mathbf{q}}}(t)$, converges \emph{exponentially fast}  to an arbitrarily close neighborhood around the time-varying optimal {modified} centralized solution to \eqref{eq:modproblem} by suitably choosing the learning rate $\tau$. While the tracking error bound is dependent on $\dot{\mathbf{p}}(t)$ and its bound, %
we do not require the parameter $\mathbf{p}(t)$ to be slowly time-varying (i.e., we do not impose constraints on the variation rate bound or require it to be known), as was assumed in \cite[Theorem 3]{tan2024continuous}, {although the contraction rate $c$ does depend on the bound on $\dot{\mathbf{p}}(t)$, as discussed in the proof of Lemma \ref{lem:contraction}}. 

Moreover, note that %
the violation-free property in Proposition \ref{prop1} %
applies %
for any value of $\mathbf{y}(t)$, including for the value $\hat{\mathbf{y}}(t)$ obtained via \eqref{eq:updatelaw1}, regardless of whether it has converged to $\hat{\mathbf{y}}^*(\mathbf{p}(t))$ and independently of the choice of $\tau$ {or $\epsilon$}. {Finally, it is also worth noting that the modified problem in \eqref{eq:modproblem} from the original equivalent problem \eqref{eq:eqproblem} to allow us to leverage the contracting properties of the distributed proximal update law does come at a cost of an arbitrarily small optimality gap that depends on $\epsilon$, which we  formally characterize  in Theorem \ref{theorem}.}

\subsection{Algorithm for Distributed Proximal Parameterized Optimization}\label{sec:algorithm}

{Using the distributed proximal update law in the previous section, our proposed approach solves the modified centralized problem in \eqref{eq:modproblem} with $\hat{\mathbf{y}}(t)$ as a (time-varying) parameter instead of a decision variable, i.e., 
\begin{align}\label{eq:modproblem_update}
 \begin{array}{c}
	\underset{\mathbf{x}}{\min} \;  \sum_{i\in\mathcal{I}} f_i(\mathbf{x}_i;p_i)+\frac{\epsilon}{2}\|\hat{\mathbf{y}}{\,-\,\mathbf{\bar{y}}}\|^2\\
    \text{s.t.} \ \  (A_i(p_i))^\top\mathbf{x}_i+(I_M \otimes \boldsymbol{\mathit{l}}_i)\hat{\mathbf{y}}+\mathbf{b}_i(p_i) \le 0, \ \ \forall i \in \mathcal{I},
    \end{array}%
\end{align} 
which has the following modified local parameterized problems for each agent $i\in \mathcal{I}$ owing to the separable cost function
\begin{align}\label{eq:localproblem_mod}
 \begin{array}{c}
	 \phi_i(\hat{\mathbf{y}})=\underset{\mathbf{x}_i}{\min} \;   f_i(\mathbf{x}_i;p_i)+\frac{\epsilon}{2N}\|\hat{\mathbf{y}}{\,-\,\mathbf{\bar{y}}}\|^2\\
    \text{s.t.} \ \  (A_i(p_i))^\top\mathbf{x}_i+\sum_{j\in \mathcal{N}_i} (\hat{\mathbf{y}}_i(t)-\hat{\mathbf{y}}_j(t))+\mathbf{b}_i(p_i) \le 0, 
    \end{array}\hspace{-0.5cm}
\end{align}
which is equivalent to the unmodified local parameterized problem in \eqref{eq:localproblem}, since $\hat{\mathbf{y}}(t)$ is not a decision variable and thus, $\arg\min_{\mathbf{x}_i} f_i(\mathbf{x}_i;p_i)+ \frac{\epsilon}{2N} \|\hat{\mathbf{y}}(t){\,-\,\mathbf{\bar{y}}}\|^2=\arg \min_{\mathbf{x}_i} f_i(\mathbf{x}_i;p_i)$.

\begin{algorithm}[t]
\caption{Distributed Proximal Parameterized Optimization Algorithm (for Agent $i \in \mathcal{I}$) \label{alg1}}
\begin{algorithmic}[1]
\STATE \textbf{Initialization}: Choose arbitrary $\boldsymbol\xi_i(0)$, ${\hat{\mathbf{y}}_i}(0)$ and $\boldsymbol\lambda_i(0)$
    \WHILE{true}
    \STATE Compute $\boldsymbol\mu_i$ via \eqref{eq:mu} 
    \STATE Send $({\hat{\mathbf{y}}_i},\boldsymbol\mu_i)$ to and gather $({\hat{\mathbf{y}}_j},\boldsymbol\mu_j)$ from neighbors $j \in\mathcal{N}_i$
    \STATE Update $\boldsymbol\xi_i$, ${\hat{\mathbf{y}}_i}$ and $\boldsymbol\lambda_i$ via \eqref{eq:updatelaw1} with $\boldsymbol\mu_j$, $j \in \mathcal{N}_i \cup \{i\}$
    \STATE Compute $\hat{\mathbf{x}}_i$ using \eqref{eq:localproblem} {(or equivalently, \eqref{eq:localproblem_mod})} with ${\hat{\mathbf{y}}_j}$, $j \in \mathcal{N}_i \cup \{i\}$
    \ENDWHILE
    \end{algorithmic}
\end{algorithm}

Then, using 
the local parameterized optimization problem in \eqref{eq:localproblem_mod} (or equivalently, \eqref{eq:localproblem}) and the update law in Proposition \ref{prop:updatelaw}}, the proposed distributed proximal parameterized optimization problem for agent $i$ is given in Algorithm \ref{alg1}, where each agent $i$ only needs to transmit variables/signals $({\hat{\mathbf{y}}_i},\boldsymbol\mu_i)$ of size $2M$ and gather signals $({\hat{\mathbf{y}}_j},\boldsymbol\mu_j)$ of the same size from each of its neighbors.

Next, we characterize the optimality gap of the proposed distributed proximal parameterized optimization, i.e., the gap between the optimal cost of the centralized parameterized  optimization problem in \eqref{eq:problem} and the ``optimal" cost obtained with our proposed approach in Algorithm \ref{alg1}. {Note that there are two sources of this optimality gap, one due to using $\hat{\mathbf{y}}$ from the update law in \eqref{eq:updatelaw1} instead of the optimal solution $\hat{\mathbf{y}}^*$ for \eqref{eq:modproblem} during the transient and  the other due to the modification in \eqref{eq:modproblem} from the original {equivalent problem in \eqref{eq:eqproblem}}}.

\begin{theorem}[Violation-Free Property and Optimality Gap] \label{theorem}
Suppose Assumptions \ref{assp1}--\ref{assp5} and all assumptions in Proposition \ref{prop:updatelaw} hold. Let $(\hat{\mathbf{x}}(t),\hat{\boldsymbol\nu}(t))$ be the minimizer and Lagrange multiplier obtained using  the local optimization problem in \eqref{eq:localproblem} {(or equivalently, \eqref{eq:localproblem_mod})}, respectively, with ${\hat{\mathbf{y}}}$ updated via the update law in \eqref{eq:updatelaw1} (with $\hat{\mathbf{x}}(t)=[\hat{\mathbf{x}}_1(t);\hdots;\hat{\mathbf{x}}_N(t)]$ and $\hat{\boldsymbol\nu}(t)=[\hat{\boldsymbol\nu}_1(t);\hdots;\hat{\boldsymbol\nu}_N(t)]\ge 0$) and let $\mathbf{x}^*(t)$ be the solution of the centralized parameterized optimization problem in \eqref{eq:problem}.
    Then, for any time-varying parameter $\mathbf{p}(t)$ with time derivative $\dot{\mathbf{p}}(t)$ (without any %
    rate restriction), %
    $\hat{\mathbf{x}}(t)$ is always a feasible (violation-free) and {locally Lipschitz continuous} solution of the centralized problem in \eqref{eq:problem} and 
 its optimality gap 
 \begin{gather}\label{eq:gap}
 \varepsilon_J(\mathbf{p}(t))\triangleq J(\hat{\mathbf{x}}(t);\mathbf{p}(t))-J(\mathbf{x}^*(t);\mathbf{p}(t))
 \end{gather} 
 satisfies the following upper and lower bounds
    \begin{enumerate}[(i)]
        \item {at each time instant $t$:} \begin{gather*} 0 \le %
        \varepsilon_J(\mathbf{p}(t))\le \|\hat{\boldsymbol\nu}(t)^\top\tilde{L}\| \bar{\varepsilon}(t){+\frac{\epsilon}{2}\|{\mathbf{y}^*(t)}{\,-\,\mathbf{\bar{y}}}\|^2},
        \end{gather*}
        \item {asymptotically as time tends to infinity:}
        \begin{align*}  
        \begin{array}{rl}0 &\le \limsup_{t \to \infty} %
        \varepsilon_J(\mathbf{p}(t))\\
                & \le \frac{{\ell_p}}{c^2}\limsup_{t \to \infty} {\sqrt{\frac{\overline{\lambda}(P(t))}{\underline{\lambda}(P(t))}}}
        \|\hat{\boldsymbol\nu}(t)^\top\tilde{L}\|\|\dot{\mathbf{p}}(t)\|\\
        & \quad {+\limsup_{t \to \infty}\frac{\epsilon}{2}\|{\mathbf{y}^*(t)}{\,-\,\mathbf{\bar{y}}}\|^2},
        \end{array}
        \end{align*}
    \end{enumerate}
            where $\tilde{L}$ is defined below \eqref{eq:compositeproblem}, {$\mathbf{y}^*(t)$ is any optimal $\mathbf{y}$ of \eqref{eq:eqproblem},} and {$\bar{\varepsilon}(t)\triangleq\underline{\lambda}(P(t))^{-\frac{1}{2}}\beta(t)$, with $\beta(t)$ denoting the right-hand side of \eqref{eq:bound} and} $P(t)$ defined below \eqref{eq:6}.
\end{theorem}

\begin{proof}First, the distributed solution $\hat{\mathbf{x}}(t)$ is a feasible {(i.e., violation-free)} solution for \eqref{eq:problem} {since the local parameterized problem in \eqref{eq:localproblem} (or equivalently, \eqref{eq:localproblem_mod}) is violation-free according to Proposition \ref{prop1} for \emph{any} $\mathbf{y}$, including the $\hat{\mathbf{y}}$ obtained from the update law in \eqref{eq:updatelaw1}.} {Moreover, $\hat{\mathbf{x}}(t)$ is locally Lipschitz continuous since each local problem is strongly convex with linearly independent constraints (Assumptions \ref{assp1} and \ref{assp5}) \cite[Theorem 3.1]{hager1979lipschitz}.}

Next, we prove item \emph{(i)}. For the lower bound {of the optimality gap $\varepsilon_J(\mathbf{p}(t))$ in \eqref{eq:gap}}, since $\hat{\mathbf{x}}(t)$ is feasible for the centralized problem by Proposition \ref{prop1}, $J(\mathbf{x}^*(t);\mathbf{p}(t)) \le J(\hat{\mathbf{x}}(t);\mathbf{p}(t))$; hence, the lower bound is 0. To obtain the upper bound, {we consider two sources of suboptimality, namely the gap between $\hat{\mathbf{y}}$ in the update law in \eqref{eq:updatelaw1} and the optimal solution $\hat{\mathbf{y}}^*$ of \eqref{eq:modproblem} during transients (denoted $\varepsilon_{J}^{\text{I}}(\mathbf{p}(t))$) and the second gap (denoted $\varepsilon_{J}^{\text{II}}(\mathbf{p}(t))$) induced by the modification in \eqref{eq:modproblem}, with optimal solution ($\hat{\mathbf{x}}^*,\hat{\mathbf{y}}^*$), from the original {equivalent problem in \eqref{eq:eqproblem}}, with optimal solution ($\mathbf{x}^*,\mathbf{y}^*$).}

For characterizing the first optimality gap $\varepsilon_{J}^{\text{I}}(\mathbf{p}(t))$ that results from applying $\hat{\mathbf{y}}$ in the update law in \eqref{eq:updatelaw1} instead of the optimal $\hat{\mathbf{y}}^*(\mathbf{p}(t))$ from solving the modified problem in \eqref{eq:modproblem}, we define the gap $\varepsilon_y(t) \triangleq \hat{\mathbf{y}}(t)-\hat{\mathbf{y}}^*(\mathbf{p}(t))$ and observe that $\varepsilon_J^{\text{I}}(\mathbf{p}(t))=\sum_i \varepsilon_{J,i}^{\text{I}}(\mathbf{p}(t))$, where $\varepsilon_{J,i}^{\text{I}}(\mathbf{p}(t))$ is the optimality gap for the local problem for agent $i\in\mathcal{I}$ in \eqref{eq:localproblem} due to the separable cost function. Then, the {modified} local problem %
with the optimal {$\hat{\mathbf{y}}^*(\mathbf{p}(t))$ (from solving \eqref{eq:modproblem})}, i.e., $\phi_i({\hat{\mathbf{y}}^*}(\mathbf{p}(t)))$ in \eqref{eq:localproblem_mod}, 
can be written as the following perturbed variant of the modified local problem with $\hat{\mathbf{y}}(t)$ and $\varepsilon_y(t)$: %
\begin{align}\label{eq:perturbedproblem}
 \begin{array}{c}
\displaystyle\underset{\mathbf{x}_i}{\min} \;   f_i(\mathbf{x}_i;p_i)+ \frac{\epsilon}{2N}\|\hat{\mathbf{y}}-\varepsilon_y{\,-\,\mathbf{\bar{y}}}\|^2\\
    \text{s.t.} \ \ \displaystyle (A_i(p_i))^\top\mathbf{x}_i+(I_M \otimes \boldsymbol{\mathit{l}}_i)\hat{\mathbf{y}}+\mathbf{b}_i(p_i) \le (I_M \otimes \boldsymbol{\mathit{l}}_i) \varepsilon_y,
    \end{array}%
\end{align} 
where $(I_M \otimes \boldsymbol{\mathit{l}}_i) \varepsilon_y(t)$ is the perturbation and $\frac{\epsilon}{2N}\|\hat{\mathbf{y}}-\varepsilon_y{\,-\,\mathbf{\bar{y}}}\|^2$ can be ignored since it does not involve a decision variable. Since the constraints of the unperturbed problem (with $\varepsilon_y=0$) are affine, the relaxed/weak Slater's condition and thus, strong duality hold. Then, by strong duality, the optimal primal and dual values of the unperturbed problem are equal, i.e.,
\begin{gather*}%
f_i(\hat{\mathbf{x}}_i;p_i)=g(\hat{\boldsymbol\nu}_i;p_i)=\min_{\mathbf{x}_i} \max_{\boldsymbol\nu_i \ge 0} \mathds{L}(\mathbf{x}_i,\boldsymbol\nu_i) \le \mathds{L}(\bar{\mathbf{x}}_i,\hat{\boldsymbol\nu}_i)
\end{gather*}
for any $\bar{\mathbf{x}}_i$ with the Lagrangian defined as $\mathds{L}(\mathbf{x}_i,\boldsymbol\nu_i)=f_i(\mathbf{x}_i;p_i)+\boldsymbol\nu_i^\top ((A_i(p_i))^\top\mathbf{x}_i+(I_M \otimes \boldsymbol{\mathit{l}}_i)\hat{\mathbf{y}}+\mathbf{b}_i(p_i))$, $\boldsymbol\nu_i\ge 0$ being the Lagrange multiplier and $g({\boldsymbol\nu}_i;p_i)$ being the dual objective function. Then, we specifically select {$\bar{\mathbf{x}}_i$ as} the optimal modified centralized solution  ${\hat{\mathbf{x}}_i^*}$. %
Thus, $(A_i(p_i))^\top{\hat{\mathbf{x}}}_i^*+(I_M \otimes \boldsymbol{\mathit{l}}_i)\hat{\mathbf{y}} +\mathbf{b}_i(p_i) \le (I_M \otimes \boldsymbol{\mathit{l}}_i) \varepsilon_y$ and the Lagrangian $\mathds{L}(\hat{\mathbf{x}}_i^*,\hat{\boldsymbol\nu}_i)$ %
above is then bounded by
$$\mathds{L}(\hat{\mathbf{x}}_i^*,\hat{\boldsymbol\nu}_i) \le f_i({\hat{\mathbf{x}}}_i^*;p_i) + \hat{\boldsymbol\nu}_i^\top (I_M \otimes \boldsymbol{\mathit{l}}_i) \varepsilon_y,$$
since $\hat{\boldsymbol\nu}_i \ge 0$. Combining the above %
inequalities, %
we obtain
\begin{gather*}
f_i(\hat{\mathbf{x}}_i;p_i)\le \mathds{L}(\hat{\mathbf{x}}^*_i,\hat{\boldsymbol\nu}_i)\le f_i(\hat{\mathbf{x}}_i^*;p_i)+\hat{\boldsymbol\nu}_i^\top (I_M \otimes \boldsymbol{\mathit{l}}_i) \varepsilon_y.
\end{gather*}
Then, summing over all $i\in \mathcal{I}$ to obtain the modified cost $J({\mathbf{x}},{\mathbf{y}};\mathbf{p})\triangleq \sum_{i\in\mathcal{I}} f_i({\mathbf{x}}_i;p_i) +\frac{\epsilon}{2}\|{\mathbf{y}}{\,-\,\mathbf{\bar{y}}}\|^2$, where $\varepsilon_{J}^{\text{I}}(\mathbf{p}(t))=J(\hat{\mathbf{x}},\hat{\mathbf{y}};\mathbf{p})- J(\hat{\mathbf{x}}^*,\hat{\mathbf{y}}^*;\mathbf{p})$, we obtain from the inequality above the following relationship between the costs
\begin{gather*}
J(\hat{\mathbf{x}},\hat{\mathbf{y}};\mathbf{p}) \le J(\hat{\mathbf{x}}^*,\hat{\mathbf{y}}^*;\mathbf{p}) +\hat{\boldsymbol\nu}^\top \tilde{L} \varepsilon_y + \frac{\epsilon  \delta\mathbf{y}}{2} \\
\Rightarrow \varepsilon_{J}^{\text{I}}(\mathbf{p}(t)) \le \hat{\boldsymbol\nu}^\top \tilde{L} \varepsilon_y + \frac{\epsilon  \delta\mathbf{y}}{2} \le \|\hat{\boldsymbol\nu}^\top\tilde{L}\| \|\varepsilon_y\| + \frac{\epsilon  \delta\mathbf{y}}{2},
\end{gather*}
with $\delta\mathbf{y}\triangleq\|\hat{\mathbf{y}}{\,-\,\mathbf{\bar{y}}}\|^2-\|\hat{\mathbf{y}}^*{\,-\,\mathbf{\bar{y}}}\|^2$. By the Rayleigh-Ritz inequality,  
${\sqrt{\underline{\lambda}(P(t))}}\|\hat{\mathbf{q}}(t)-\hat{\mathbf{q}}^*(\mathbf{p}(t))\|\le\|\hat{\mathbf{q}}(t)-\hat{\mathbf{q}}^*(\mathbf{p}(t))\|_{P(t)}$ with $\underline{\lambda}(P(t))> 0$. Thus, by \eqref{eq:bound} in Proposition \ref{prop:updatelaw},  \begin{align}\label{eq:boundepsy}\begin{array}{r}\|\varepsilon_y(t)\| \le \underline{\lambda}(P(t))^{{-\frac{1}{2}}}({e^{-ct}} \|\hat{\mathbf{q}}(0)-\hat{\mathbf{q}}^*(\mathbf{p}(0))\|_{P(0)}\\  +\frac{{\ell_{p}}}{c} \int_0^t e^{{-c(t-s)}}{\sqrt{\overline{\lambda}(P(s))}}\|\dot{\mathbf{p}}({s})\| ds).
 \end{array}\end{align}

{Next, for characterizing the second optimality gap $\varepsilon_{J}^{\text{II}}(\mathbf{p}(t))$, note that the unmodified and modified centralized parameterized problem in \eqref{eq:eqproblem} and \eqref{eq:modproblem}, respectively, primarily differ by the $\frac{\epsilon}{2}\|\mathbf{y}{\,-\,\mathbf{\bar{y}}}\|^2$ term in the objective function of the latter. It can then be deduced that
\begin{gather*}
    \sum_{i\in\mathcal{I}} f_i(\hat{\mathbf{x}}^*_i;p_i)+\frac{\epsilon}{2}\|\hat{\mathbf{y}}^*{\,-\,\mathbf{\bar{y}}}\|^2 \le \sum_{i\in\mathcal{I}} f_i(\mathbf{x}^*_i;p_i)+\frac{\epsilon}{2}\|\mathbf{y}^*{\,-\,\mathbf{\bar{y}}}\|^2,\\
    \sum_{i\in\mathcal{I}} f_i(\hat{\mathbf{x}}^*_i;p_i) \ge \sum_{i\in\mathcal{I}} f_i({\mathbf{x}}^*_i;p_i),
\end{gather*}
where $({\mathbf{x}}^*,{\mathbf{y}}^*)$ is the optimal solution of \eqref{eq:eqproblem} and $(\hat{\mathbf{x}}^*,\hat{\mathbf{y}}^*)$ is the optimal solution of \eqref{eq:modproblem}, since $({\mathbf{x}}^*,{\mathbf{y}}^*)$ is a feasible {(but potentially suboptimal)} solution of \eqref{eq:modproblem} and $\sum_{i\in\mathcal{I}} f_i({\mathbf{x}}^*_i;p_i)$ is the smallest attainable solution to \eqref{eq:modproblem}. Hence, 
\begin{align*}
\begin{array}{rl}
    \varepsilon_{J}^{\text{II}}(\mathbf{p}(t))&\!\!\!\triangleq \sum_{i\in\mathcal{I}} f_i(\hat{\mathbf{x}}^*_i;p_i)+\frac{\epsilon}{2}\|\hat{\mathbf{y}}^*{-\mathbf{\bar{y}}}\|^2 - \sum_{i\in\mathcal{I}} f_i(\mathbf{x}^*_i;p_i)\\ &\!\!\!\le \frac{\epsilon}{2}\|\mathbf{y}^*{\,-\,\mathbf{\bar{y}}}\|^2.
    \end{array}
\end{align*}

}

{Finally, since $\varepsilon_{J}^{\text{I}}(\mathbf{p}(t))+\varepsilon_{J}^{\text{II}}(\mathbf{p}(t))=\varepsilon_J(\mathbf{p}(t))+\frac{\epsilon}{2}\|\hat{\mathbf{y}}-\mathbf{\bar{y}}\|^2$, summing the above bounds yields $\varepsilon_J(\mathbf{p}(t))\le \|\hat{\boldsymbol\nu}^\top\tilde{L}\| \|\varepsilon_y\|+\frac{\epsilon}{2}(\|\mathbf{y}^*-\mathbf{\bar{y}}\|^2-\|\hat{\mathbf{y}}^*-\mathbf{\bar{y}}\|^2)\le \|\hat{\boldsymbol\nu}^\top\tilde{L}\| \|\varepsilon_y\|+\frac{\epsilon}{2}\|\mathbf{y}^*-\mathbf{\bar{y}}\|^2$, which, along with \eqref{eq:boundepsy}, proves the upper bound of \emph{(i)}.}

The bounds in item \emph{(ii)} can be obtained by taking the limit supremum of \emph{(i)}, similarly as in Proposition \ref{prop:updatelaw}.
\end{proof}

Thus, the convergence rate of the optimality gap of our proposed approach is also \emph{exponential} and the gap can be made arbitrarily small by suitably choosing $\tau$ {and $\epsilon$} without any slowly time-varying assumption on the parameter $\mathbf{p}(t)$ as in \cite[Theorem 3]{tan2024continuous}. %
{Note, however, that the choice of $\epsilon > 0$ in \eqref{eq:updatelaw1} that dictates the optimality gap also affects the contraction rate $c$ {and often also risks inducing numerical stiffness of the resulting ordinary differential equations (ODEs) in \eqref{eq:updatelaw1}}. {Moreover, we can observe from Theorem \ref{theorem} that the tuning parameter/constant $\mathbf{\bar{y}}$ plays the role of reducing the optimality gap if it can be chosen to be close enough to {some optimal $\mathbf{y}^*(t)$ of \eqref{eq:eqproblem}} for all $t$, e.g., as the midpoint of the range of {$\mathbf{y}^*(t)$} for all $t$. Nonetheless, if the range of {$\mathbf{y}^*(t)$} is unknown, it can be simply chosen as 0, which does not present a significant problem since $\epsilon$ can be chosen to be arbitrarily small.} Finally,}
while the optimal KKT multipliers/dual variables 
$\hat{\boldsymbol\nu}_i$ of \eqref{eq:localproblem} are needed for characterizing the optimality gap, the proposed Algorithm \ref{alg1} only needs to compute the primal variables $\hat{\mathbf{x}}_i$; hence, our algorithm can utilize any (convex) optimization strategies, whether with primal-dual or primal methods.

\begin{figure*}[t]
\centering
\begin{subfigure}[ht]{0.425\linewidth}
        \includegraphics[width=0.9\linewidth,trim={0.725cm 0.4cm 1cm 0.2cm}]{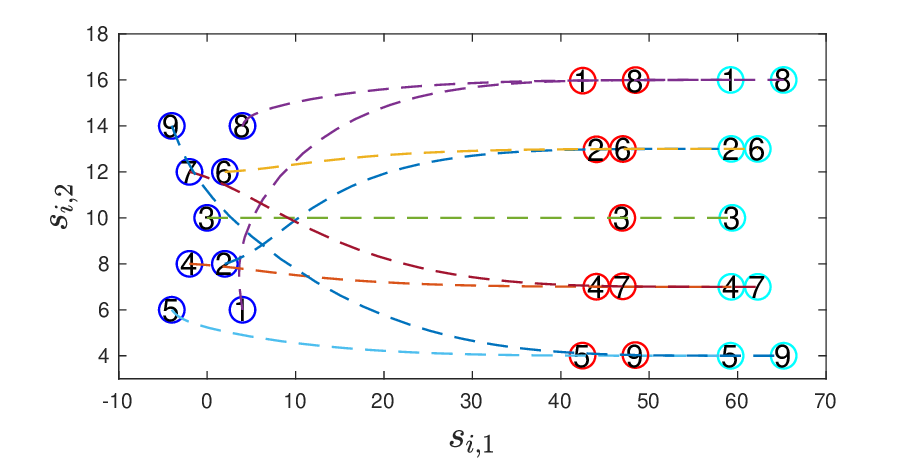}
        \caption{Nominal case}
        \label{fig:nom_states}
    \end{subfigure}
        \begin{subfigure}[ht]{0.425\linewidth}
        \includegraphics[width=0.9\linewidth,trim={0.725cm 0.4cm 1cm 0.cm}]{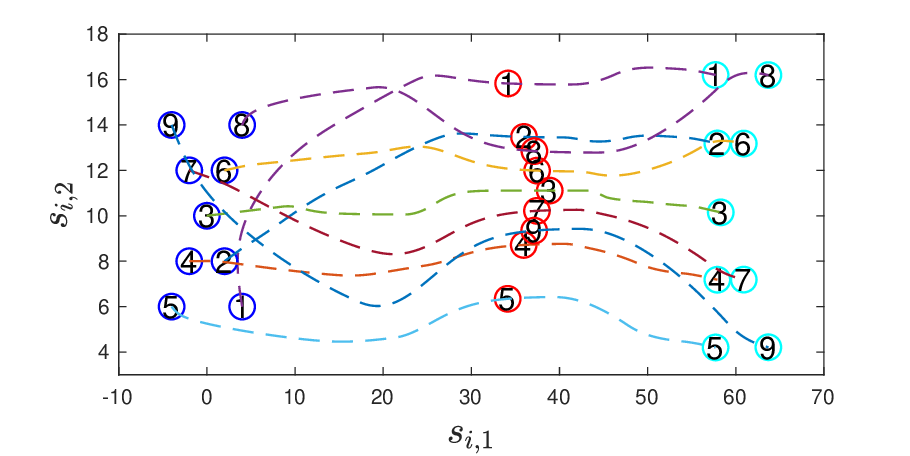}
        \caption{Naive distributed case}
        \label{fig:naive_states}
    \end{subfigure}\\
    \begin{subfigure}[ht]{0.425\linewidth}
        \includegraphics[width=0.9\linewidth,trim={0.25cm 0.4cm 1cm 0.5cm}]{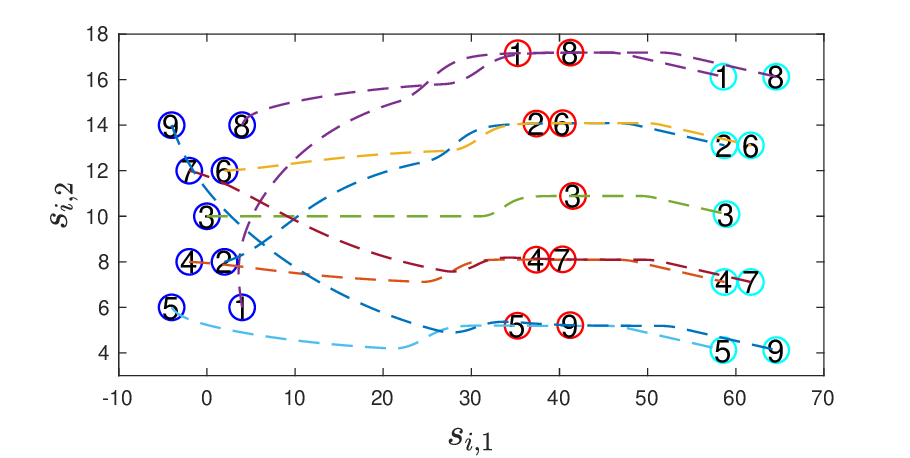}
        \caption{Centralized and distributed cases: %
        saddle-point with local problem \cite{mestres2023distributed}, primal-dual  \cite{tan2024continuous} and proposed proximal method }
        \label{fig:opt_states}
    \end{subfigure}
    \begin{subfigure}[ht]{0.425\linewidth}
        \includegraphics[width=0.9\linewidth,trim={0.25cm 0.4cm 1cm 0.7cm}]{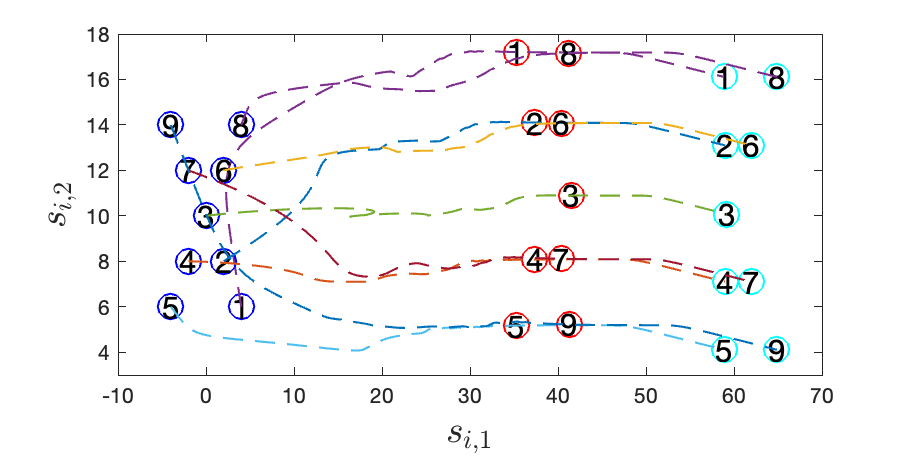}
        \caption{Saddle-point with (modified) safe gradient flow \cite{mestres2023distributed}}
        \label{fig:gradflow_states}
    \end{subfigure}

    \caption{State trajectories for safe distributed coordination of 9 agents with the initial, intermediate ($t=15$ sec), and final states in purple, red and cyan, respectively.}
    \label{fig:states}
\end{figure*}

\section{Application: Safe Distributed Control Barrier Functions}\label{sec:safe-dCBF}

In this section, we apply our proposed algorithm to the safe distributed control problem that is based on  coupled control barrier functions, {as in \cite{tan2024continuous}}. Consider a multi-agent system with $N$ agents, with the dynamics of each agent $i \in \mathcal{I}$  given by
\begin{align}\label{eq:statedynamics}
\dot{s}_i =\mathfrak{f}_i(s_i)+\mathfrak{g}_i(s_i)\mathbf{x}_i,
\end{align}
where $s_i$ is the state vector of agent $i$, and $\mathfrak{f}_i$ and $\mathfrak{g}_i$ are locally Lipschitz maps.  $\mathbf{x}_i$ is the control input of agent $i$ that is to be designed for ensuring safety, defined as the satisfaction of %
$M$ coupled state constraints %
at all times:
\begin{align}\label{eq:maCBF}
h^m(s_1,\hdots,s_N) \ge 0, \quad \forall m \in \mathcal{M},
\end{align}
where $h^m$ are continuously differentiable control barrier functions (CBFs) with the associated zeroing 
CBF conditions \cite{ames2016control} %
given as follows with an extended class $\mathcal{K}$ function $\alpha$:
\begin{align*}%
\begin{array}{c}
    \sum_{i \in \mathcal{I}} (\nabla_{s_i} h^m)^\top (\mathfrak{f}_i(s_i)+\mathfrak{g}_i(s_i)\mathbf{x}_i) \ge -\alpha(h^m(s_1,\hdots,s_N)).
\end{array}
\end{align*}
The above can be written as the
inequalities in \eqref{eq:problem} with $(\mathbf{a}_i^m)^\top (p_i) = -(\nabla_{s_i} h^m)^\top \mathfrak{g}_i(s_i)$, {$b^m_i (p_i),\, i\in\mathcal{I}$  such that $\sum_{i\in\mathcal{I}} b^m_i (p_i)=-\sum_{i\in \mathcal{I}}(\nabla_{s_i} h^m)^\top \mathfrak{f}_i(s_i) - \alpha(h^m(s_1,\hdots,s_N))$}, %
and $\alpha$ as any extended class $\mathcal{K}$ function. 

Moreover, quadratic program (QP)-based control barrier functions for the multi-agent system are often expressed as in \eqref{eq:problem} with $f_i(\mathbf{x}_i;p_i)= \frac{1}{2}\|\mathbf{x}_i-\mathbf{x}_{i,nom}\|^2$ for some given nominal/legacy control input $\mathbf{x}_{i,nom}$. 
From the CBF literature, e.g., \cite{ames2016control,pati2023robust}, safety, i.e., forward invariance of the safe set in \eqref{eq:maCBF}, is guaranteed if a locally Lipschitz control input $\mathbf{x}_i$, $i \in \mathcal{I}$, satisfies the above constraints for all time.

From the above description, it is evident that this safe distributed control problem is a special case of our problem in \eqref{eq:problem} and hence, the proposed Algorithm \ref{alg1} can be directly applied with all the parameters already defined apart from $\nabla_{\boldsymbol\xi_i} f_i(\boldsymbol{\xi}_i;p_i)$, which in this case is equal to $\boldsymbol\xi_i-\mathbf{x}_{i,nom}$. 
Note that each agent only requires the knowledge of its ego/own states and those of its neighbors that share the same state constraint (e.g., nearby agents for collision avoidance), i.e., $p_i=\{s_j\}_{j \in \mathcal{N}_i \cup \{i\}}$. Further, $\mathfrak{f}_i$ and $\mathfrak{g}_i$ remain private to agent $i$ and are not needed even by the neighbors for %
the proposed safe distributed control via %
Algorithm \ref{alg1}. {Moreover, the resulting control input $\hat{\mathbf{x}}(t)$ is locally Lipschitz continuous by Theorem \ref{theorem}, which is consistent with the locally Lipschitz requirement on control inputs in standard CBF results \cite{ames2016control}.} %

\section{Illustrative Example}\label{sec:example}
In this example, we demonstrate the effectiveness of our approach  for safe distributed control of a
multi-agent system with 9 agents using the same example as in \cite{tan2024continuous} for the sake of comparison. Each agent has two states, $s_i = [s_{i,1};s_{i,2}] \in \mathbb{R}^2$ with single integrator dynamics, i.e., $\dot{s}_{i}(t)=\mathbf{x}_i(t)$, $i\in\{1,\hdots,9\}$ with control input  $\mathbf{x}_i\in\mathbb{R}^2$.  The coordination task is to transform the formation of the multi-agent system from the initial formation at time $0$ seconds, $s_0 = [s_1(0); s_2(0); \hdots; s_9(0)] $ $=
[4; 6; 2; 8; 0; 10; -2; 8; -4; 6; 2; 12; -2; 12; 4; 14; -4; 14]$ to the target formation 
$s_d = [s_{1,d}; s_{2,d}; \hdots; s_{9,d}]$ $= [60; 16; 60; 13; 60; 10; 60; 7; 60; 4; 63; 13; 63; 7; 66; 16; 66; 4]$ (shown in purple and cyan, respectively, in Fig. \ref{fig:states}). The communication graph among the agents has the following connections: \circled{1}-\circled{2}-\circled{3}-\circled{4}-\circled{5} and \circled{8}-\circled{6}-\circled{3}-\circled{7}-\circled{9}, with agent 3, referred to as the leader, present in both (cf. \cite[Fig. 3]{tan2024continuous}).

Each agent $i \in \mathcal{I}$ has access to the desired
relative position $s_{ij,d} = s_{j,d}- s_{i,d}, j \in \mathcal{N}_i$ and its absolute
position $s_i$, and the leader agent 3 %
additionally 
 knows
its target position $s_{3,d}$. An intuitive distributed protocol for
fulfilling this task is, as in \cite{tan2024continuous},  given by
$$\mathbf{x}_{nom,i}(s_i, \{s_j\}_{j\in\mathcal{N}_i} ) = \textstyle\sum_{j\in\mathcal{N}_i}
(s_{ij,d} - s_{ij}) + \delta_i(s_{i,d} - s_i),$$
with $s_{ij} = s_j-s_i$,  $\delta_3=1$ and $\delta_k=0$, $k\in \mathcal{I} \setminus \{3\}$. %

Similarly, we consider the following coupled
state constraints in \cite{tan2024continuous} during the formation transition as safety constraints (instead of collision avoidance) given
by
\begin{align*}
\begin{array}{l}
h_1(t, s_1, \hdots, s_9) = 30 + t - 0.1
\sum_{i\in\mathcal{I}}
(s_{i,1} + s_{i,2}) \ge 0, \\
h_2(t, s_1, \hdots, s_9) = 10 + t - 0.1
\sum_{i\in\mathcal{I}}
(s_{i,1} - s_{i,2}) \ge 0, 
\end{array}
\end{align*}
where the first constraint can be interpreted as
a gradual relaxation on a source limit and the second as a gradual relaxation on the difference limit between 
resources \cite{tan2024continuous}.

The corresponding centralized QP %
associated with the multi-agent control barrier functions is  
\begin{gather*}
\begin{array}{l}
\min_{\mathbf{x}_1,\hdots,\mathbf{x}_9} \sum_{i\in \mathcal{I}}\frac{1}{2}\|\mathbf{x}_i - \mathbf{x}_{nom,i}\|^2\\
{s.t.\ } \sum_{i \in \mathcal{I}}
\begin{bmatrix}0.1 & 0.1\end{bmatrix} \mathbf{x}_i - h_1(t, s_1, \hdots, s_9) - 1 \le 0,\\
\phantom{s.t.\ } \sum_{i \in \mathcal{I}}
\begin{bmatrix}0.1 & -0.1\end{bmatrix} \mathbf{x}_i - h_2(t, s_1,\hdots, s_9) - 1 \le 0,
\end{array}
\end{gather*}
with $\alpha$ being the identity function, while the local %
QP-based controller is given by
\begin{gather*}
\begin{array}{l}
\min_{\mathbf{x}_i} \frac{1}{2}\|\mathbf{x}_i - \mathbf{x}_{nom,i}\|^2\\
{s.t.\ } 
[0.1 \ 0.1]\mathbf{x}_i +0.1(s_{i,1} + s_{i,2}) + \boldsymbol{\mathit{l}}_i \hat{\mathbf{y}}^1 - (31+t)/9 \le 0,\\
\phantom{s.t.\, } 
[0.1 \, {-0.1}]\mathbf{x}_i + 0.1(s_{i,1} - s_{i,2}) + \boldsymbol{\mathit{l}}_i \hat{\mathbf{y}}^2 - (11+t)/9 \le 0,
\end{array}
\end{gather*}
where $\boldsymbol{\mathit{l}}_i$ is the $i$-th row of the Laplacian matrix and the auxiliary variables $\hat{\mathbf{y}}^1, \hat{\mathbf{y}}^2$ are  updated locally according to \eqref{eq:updatelaw1}. 

  \begin{figure}[t]
\centering
\begin{subfigure}[ht]{0.7\linewidth}
        \centering\includegraphics[width=1.0\linewidth,trim={0.2cm 1.2cm 0.5cm 1.5cm,clip}]{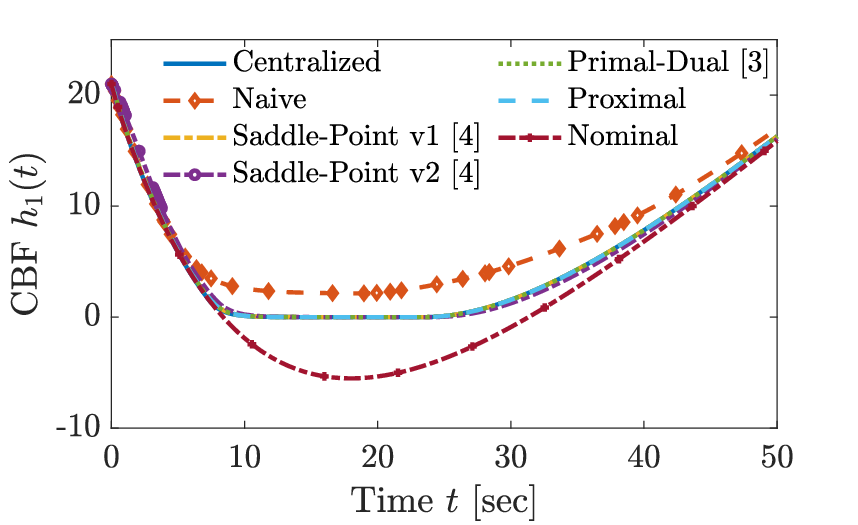}
        \label{fig:h1}
    \end{subfigure}\\
    \begin{subfigure}[ht]{0.7\linewidth}
        \centering\includegraphics[width=1.0\linewidth,trim={0.2cm 1cm 0.5cm 0.7cm}]{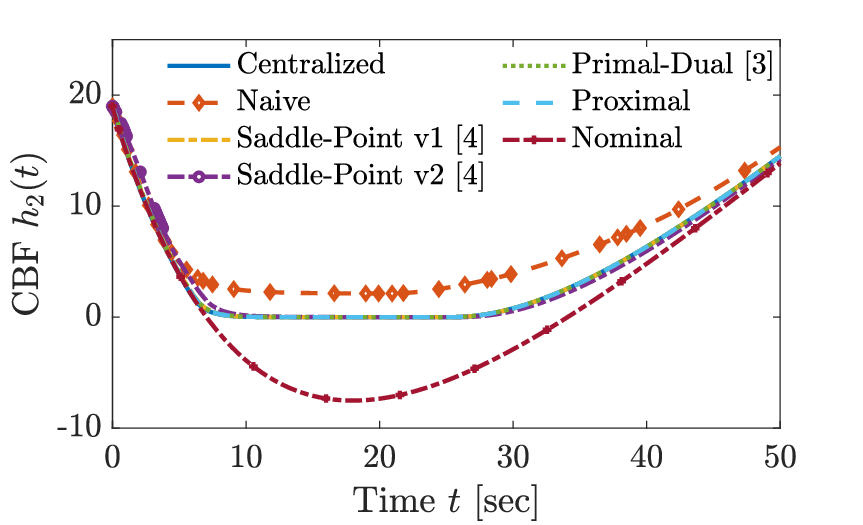}
        \label{fig:h2}
    \end{subfigure}
        \caption{Time evolution of the CBF values, $h_1$ (top) and $h_2$ (bottom) for safe distributed coordination of 9 agents.}
    \label{fig:CBF}
\end{figure}
  \begin{figure}[t]
\centering
            \begin{subfigure}[ht]{0.7\linewidth}
        \centering\includegraphics[width=1.0\linewidth,trim={0.2cm 1.2cm 0.3cm 1.5cm}]{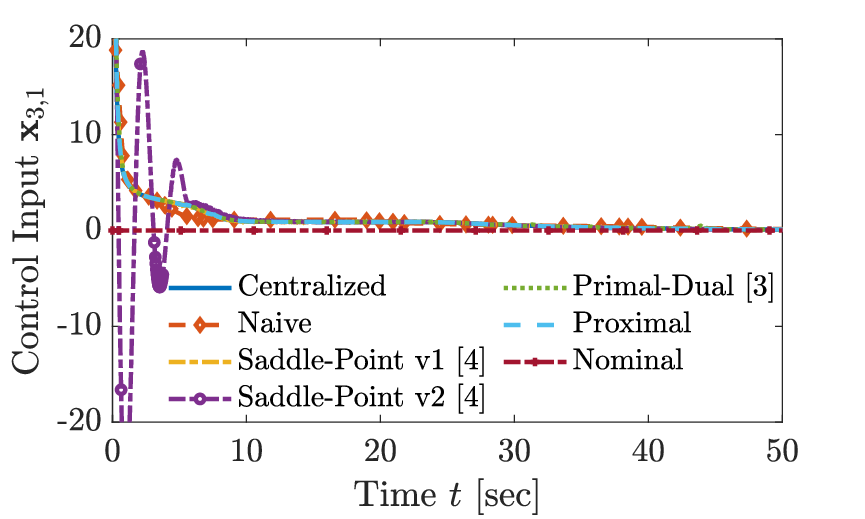}
        \label{fig:u1}
    \end{subfigure}\\
        \begin{subfigure}[ht]{0.7\linewidth}
        \centering\includegraphics[width=1.0\linewidth,trim={0.2cm 1cm 0.3cm 0.7cm}]{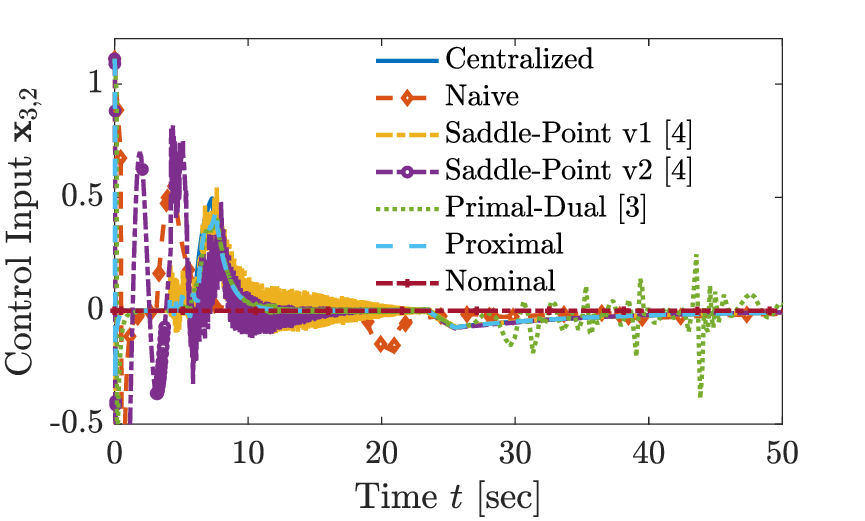}
        \label{fig:u2}
    \end{subfigure}

    \caption{Time evolution of  the control inputs of the leader agent 3, $\mathbf{x}_{3,1}$ (top) and $\mathbf{x}_{3,2}$ (bottom) for safe distributed coordination of 9 agents. Other control input signals have similar trends; thus, they are omitted for brevity.}
    \label{fig:input}
\end{figure}

  \begin{figure}[t]
\centering
\begin{subfigure}[ht]{0.7\linewidth}
\centering\includegraphics[width=0.95\linewidth,trim={0.2cm 1.2cm 0.3cm 0.5cm,clip}]{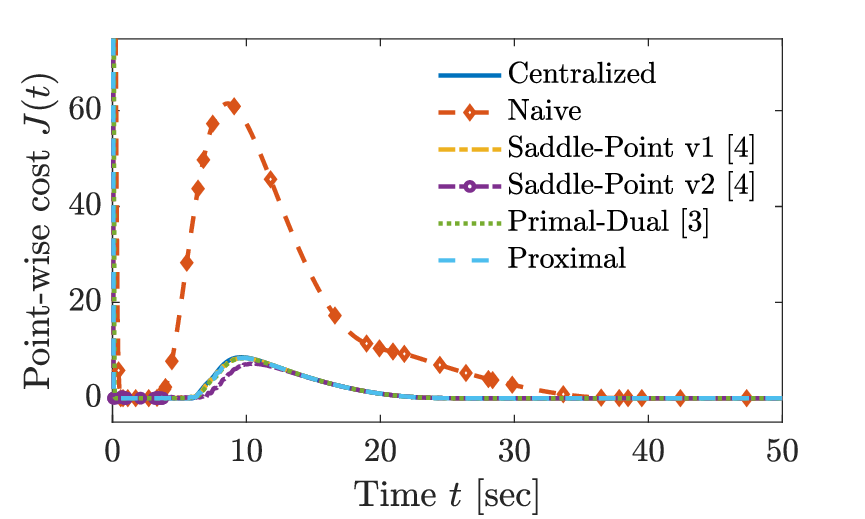}
        \label{fig:J1}
    \end{subfigure}\\
        \begin{subfigure}[ht]{0.7\linewidth}
        \centering\includegraphics[width=0.95\linewidth,trim={0.2cm 0.2cm 0.3cm 0.7cm}]{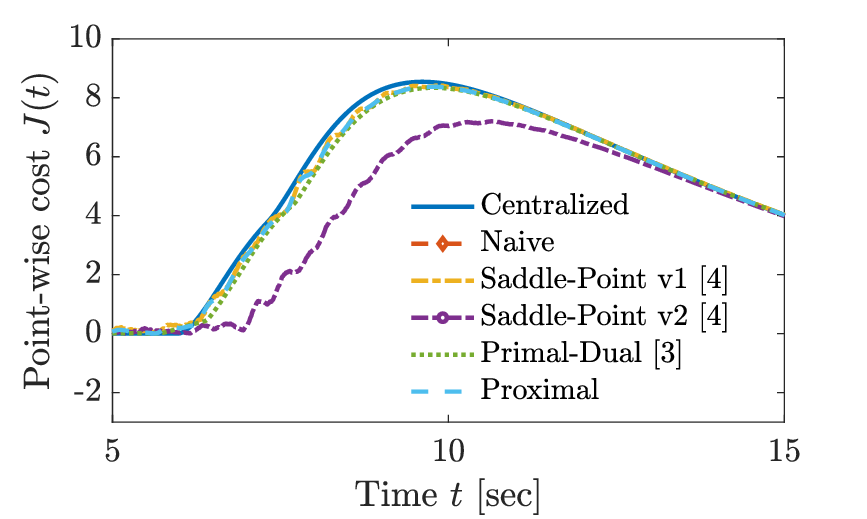}
        \label{fig:J2}
    \end{subfigure}

    \caption{Time evolution of the cost $\sum_{i \in \mathcal{I}} \frac{1}{2}\|\mathbf{x}_i-\mathbf{x}_{nom,i}\|^2$  for safe distributed coordination of 9 agents (bottom plot is a zoomed-in/enlarged version of the top).}
    \label{fig:cost}
\end{figure}

In Fig. \ref{fig:states}, we present the state trajectories of seven %
cases, {where the best tuning parameters are chosen from extensive simulations on a MacBook Air with an M4 chip to minimize computational time while staying close to the centralized case}:
\begin{enumerate}[1)]
\item the nominal case, where the controller $\mathbf{x}_{nom,i}$ is applied;
\item the centralized case, where the centralized QP  is solved; 
\item the naive distributed case, where the local QP is solved with $\hat{\mathbf{y}}^1=\hat{\mathbf{y}}^2=0$;  
\item the projected saddle-point case (v1) in \cite{mestres2023distributed} without the safe gradient flow component (replaced by the local optimization problem in \eqref{eq:localproblem}); 
\item the projected saddle-point case (v2) with  (modified) safe gradient flow in \cite{mestres2023distributed}; \item the primal-dual distributed case in \cite{tan2024continuous}, where the primal and dual solutions of the local QP are used along with a {discontinuous} update law for $\hat{\mathbf{y}}^1,\hat{\mathbf{y}}^2$; 
\item the proposed proximal distributed case with $\tau=0.05${, $\epsilon=10^{-7}$,} {$\mathbf{\bar{y}}=0$,} and $\gamma=3$.
\end{enumerate}
{The state trajectories of the centralized case in Fig. \ref{fig:opt_states} are used as the optimal baseline when the CBF constraints are satisfied, which deviates from the nominal state trajectories in Fig. \ref{fig:nom_states} that do not satisfy the CBF constraints. Thus, Fig. \ref{fig:opt_states} also indicates that Cases 4, 6, and 7 are optimal since their trajectories coincide with the centralized optimal trajectories, while the naive and the second saddle-point approaches in Figs. \ref{fig:naive_states} and \ref{fig:gradflow_states}, respectively lead to somewhat significant deviations from the baseline. Further, replacing the \texttt{sign} function with the smoothed \texttt{sat} function from~\cite{tan2024continuous} in Case~6 also yielded significant deviations from the optimal trajectories in Fig.~\ref{fig:opt_states} (omitted for brevity), despite reducing input chattering and lowering computation time from 900--9000\,s to 85--6953\,s, which is still far slower than Cases~4 and~5, which complete in 15--250\,s and 3--118\,s (with smaller times leading to larger deviations), respectively, and the proposed proximal method, which completes in just 17--70\,s (with minor or no deviations).}

A similar observation can be obtained from Figs. \ref{fig:CBF} and \ref{fig:cost}, where the nominal case violates the coupled safety constraints, while the naive distributed case deviates substantially from the centralized case. %
On the other hand, the solutions for the saddle-point (v1), primal-dual and proximal distributed cases are very close to that of the centralized case, indicating their effectiveness, with the proposed proximal  and the saddle-point cases having costs that are slightly closer to the centralized case when the plot is enlarged in Fig. \ref{fig:cost} (bottom). {Further, the saddle-point (v2) distributed case with safe gradient flow that was modified from \cite{mestres2023distributed} to account for %
time-varying parameters, without which safety has been observed to be violated in our simulations, %
led to significantly increased signal chattering (cf. Fig. \ref{fig:input} (bottom)) and  higher computational time, %
and further deviations from the  centralized solution (cf. Fig. \ref{fig:gradflow_states}).}

{Finally, our simulations show that varying $\epsilon$ over the range from $10^{-7}$ to $ 10^{-1}$ had a negligible effect on computation time, despite the theoretical risk of stiffer ODEs in \eqref{eq:updatelaw1} for small $\epsilon$. Moreover, %
 the influence of $\bar{\mathbf{y}}$ is minimal since $\epsilon$ is small, and $\bar{\mathbf{y}}$ can be simply set to zero. Further, larger $\tau$ and smaller $\gamma$ both yield shorter computation times but at the cost of slightly greater deviation from the centralized solution.} %

\section{Conclusion}

This article introduced a distributed, continuous-time parameterized optimization algorithm with {continuously differentiable update signals and} guaranteed coupled constraint satisfaction. Our method achieved exponential convergence of iterated variables toward their time-varying optimal values, even with rapid parameter changes. We also derived bounds on the optimality gap between our distributed method and the centralized  solution, which %
exponentially decreases to arbitrarily close to zero. Further, we implemented the algorithm in safe distributed control problems with multiple coupled CBF constraints, ensuring both safety and violation-free performance as the system states evolve, which was confirmed to be effective %
in our simulations. Our work also contributed to developing a new distributed approach for a class of time-varying convex optimization problems in large-scale networked systems. Future directions include considering contraction-based distributed update laws with finite-time convergence and/or exact equilibrium tracking.

\bibliographystyle{IEEEtran}
\bibliography{main}

\end{document}